\documentclass[12pt,reqno]{amsart}

\usepackage{amssymb}
\usepackage[all]{xy}

\usepackage{hyperref}

\numberwithin{equation}{section}

\newtheorem{theorem}{Theorem}[section]
\newtheorem{proposition}[theorem]{Proposition}
\newtheorem{lemma}[theorem]{Lemma}

\theoremstyle{definition}

\begin{document}

\baselineskip=15pt

\title[Tannakian category of holomorphic Lie algebroid connections]{Tannakian category
for holomorphic Lie algebroid connections}

\author[I. Biswas]{Indranil Biswas}

\address{Department of Mathematics, Shiv Nadar University, NH91, Tehsil Dadri,
Greater Noida, Uttar Pradesh 201314, India}

\email{indranil.biswas@snu.edu.in, indranil29@gmail.com}

\author[A. J. Parameshwaran]{A. J. Parameswaran}

\address{Kerala School of Mathematics, Kunnamangalam PO, Kozhikode, Kerala, 673571, India}

\email{param@ksom.res.in}

\author[A. Singh]{Anoop Singh}

\address{Department of Mathematical Sciences, Indian Institute of Technology (BHU), Varanasi 221005, India}

\email{anoopsingh.mat@iitbhu.ac.in}



\date{}

\begin{abstract}
Let $(V,\, \phi)$ be a holomorphic Lie algebroid over a compact connected Riemann surface $X$. We consider 
the category of integrable holomorphic $(V, \,\phi)$--connections on $X$, and also a full subcategory of it 
consisting of those integrable $(V, \,\phi)$--connections for which the underlying vector bundle is 
holomorphically trivial. It is shown that these two are neutral Tannakian categories provided the anchor 
map $\phi$ is surjective. We study the characters of corresponding affine group schemes. Also established
is an equivalence between certain tensor categories associated with Lie algebroid connections.
\end{abstract}

\maketitle

\section{Introduction}

Let $X$ be a compact connected Riemann surface. Its holomorphic tangent and cotangent bundles are
denoted by $TX$ and $K_X$ respectively. A holomorphic connection on a holomorphic vector bundle $E$
on $X$ is a $\mathbb{C}$--linear map
$$
D\ :\ E\ \longrightarrow\ E\otimes K_X
$$
such that the Leibniz rule $$D(fs) \,=\, fD(s) + s\otimes df$$ is satisfied for all locally defined holomorphic sections $s$ of $E$
and all locally defined holomorphic functions $f$ on $X$. Not every holomorphic
vector bundle admits a holomorphic connection. To explain its criterion, for any holomorphic vector
bundle $E$ on $X$, consider a holomorphic decomposition of $E$
$$
E \ =\ \bigoplus_{i=1}^\ell E_i
$$
into a direct sum of indecomposable holomorphic vector bundles. A theorem of Atiyah says that for any
other holomorphic decomposition of $E$ into a direct sum of indecomposable holomorphic vector bundles, the
isomorphism classes of the direct summands are simply a permutation of the isomorphism classes of
$E_i$, $1\, \leq\, i\, \leq\, \ell$ \cite{At1}. The holomorphic vector bundle $E$ admits a holomorphic
connection if and only if the degree of every $E_i$, $1\, \leq\, i\, \leq\, \ell$, is zero \cite{At2}, \cite{We}.

A holomorphic Lie algebroid is a generalization of $TX$. It consists of a holomorphic vector bundle $V$ on $X$
--- which is equipped with the structure of a Lie algebra (similar to the Lie bracket operation on $TX$) --- and
an anchor map $\phi\, :\, V\, \longrightarrow\, X$ which is compatible with the Lie algebra structures of $V$ 
and $TX$. The notion of holomorphic connections on a holomorphic vector bundle $E$ generalizes to that of Lie algebroid connection on 
$E$. Here we consider holomorphic vector bundles on $X$ equipped with a Lie algebroid connection. In 
\cite{ABKS}, a criterion for the existence of Lie algebroid connection on a holomorphic vector bundle over 
$X$ is given.

We study the neutral Tannakian category of Lie algebroid connections.
More precisely, let $\mathcal{C}_{dR}(V, \phi, X)$ denote the 
category of integrable $(V,\, \phi)$--connections $X$. Then, we prove the following:

\begin{theorem}
\label{Thm:0.1}
Suppose that the anchor map $\phi \,: \, V \longrightarrow TX$ is surjective. Then,
$\mathcal{C}_{dR}(V, \phi, X)$ is a rigid abelian tensor category. 
\end{theorem} 

Let $\mathcal{V}ect_{\mathbb{C}}$ denote the category of finite dimensional vector spaces over 
$\mathbb{C}$. Fix a point $x_0 \,\in\, X$. Define a functor $\omega_{x_0} \,:\, \mathcal{C}_{dR}(V, \phi, 
X) \, \longrightarrow\, \mathcal{V}ect_{\mathbb{C}}$ by sending a holomorphic $(V,\, \phi)$-connection 
$(E,\, \nabla)$ to the fiber $E\vert_{x_0}$ of $E$ over $x_0$. We prove the following:

\begin{proposition}
Suppose that the anchor map $\phi \, : \, V \,\longrightarrow\, TX$ is surjective. Then,
$\mathcal{C}_{dR}(V, \phi, X)$ is a neutral Tannakian category with fiber functor $\omega_{x_0}$
in \eqref{funct}.
\end{proposition}

Let $\mathcal{T}_{dR}(V, \phi, X)$ be the full subcategory of $\mathcal{C}_{dR}(V, \phi, X)$ whose objects 
are those integrable $(V,\, \phi)$--connections $(E,\, \nabla)$ for which the holomorphic vector bundle $E$ 
is holomorphically trivial. Let $\omega'_{x_0}$ be the restriction of the fiber functor $\omega_{x_0}$ to 
$\mathcal{T}_{dR}(V, \phi, X)$. Then, we show that the pair $(\mathcal{T}_{dR}(V, \phi, X),\, 
\omega'_{x_0})$ is a neutral Tannakian category (see Proposition \ref{prop:2}).

Let $\Upsilon_{(V,\phi)}(X, x_0)$ and $\Theta_{(V,\phi)}(X, x_0)$ denote the affine group schemes 
associated with the neutral Tannakian categories $\mathcal{C}_{dR}(V, \phi, X)$ and $\mathcal{T}_{dR}(V, 
\phi, X)$ respectively. Let $\mathbb{X} (\Theta_{(V,\phi)}(X, x_0))$ and $\mathbb{X}(\Upsilon_{(V,\phi)}(X, 
x_0))$ denote the group of characters. We prove the following (see Theorem \ref{thm:2}):

\begin{theorem}\label{thm:0.2}
Suppose the anchor map $\phi$ is surjective.
\begin{enumerate}
\item[(a)] The homomorphism
$$
\Psi\ :\ \mathrm{H}^0(X,\, V^*)^0 \ \longrightarrow \ \mathbb{X} (\Theta_{(V,\phi)}(X, x_0))
$$
(see \eqref{d11}) that sends any $\alpha\,\in\, \mathrm{H}^0(X,\, V^*)^0$ to the isomorphism class
$(\mathcal{O}_X,\, d^0_V + \alpha)$ (see \eqref{d0}) is an isomorphism.

\item[(b)] The following two hold:
\begin{enumerate}
\item[(1)] The group $\mathbb{X}(\Upsilon_{(V,\phi)}(X, x_0))$
fits into the short exact sequence
$$
1 \,\longrightarrow \, \mathbb{X} (\Theta_{(V,\phi)}(X, x_0)) \, \longrightarrow \,
\mathbb{X}(\Upsilon_{(V,\phi)}(X, x_0)) \, \longrightarrow \, \mathrm{Pic}(X)_0 \,\longrightarrow\, 1
$$
(see \eqref{d12}.

\item[(2)] If the Lie algebroid $(V,\,\phi)$ is split (see \eqref{eta}), then the group $\mathbb{X}(\Upsilon_{(V,
\phi)}(X, x_0))$ fits into the short exact sequence
$$
1 \,\longrightarrow \, \mathbb{X} (\Theta_{(V,\phi)}(X, x_0)) \, \longrightarrow \,
\mathbb{X}(\Upsilon_{(V,\phi)}(X, x_0)) \, \longrightarrow \, \mathrm{Pic}^0(X)\, \longrightarrow\, 1.
$$
\end{enumerate}
\end{enumerate}
\end{theorem}

Next, consider the finite dimensional complex vector space $M \, :=\, \mathrm{H}^0(X,\, V^*)$. Let 
$\mathbf{T}(M^*)$ denote the tensor algebra on the vector space $M^*$, where $M^*$ is the dual of the 
vector space $M$. We consider the tensor category $\mathbf{T}(M^*)$\textbf{--Mod}.

Let $\mathcal{MC}_{dR}^{tr}(V, \phi, X)$ denote the category whose objects are pairs $(E,\, \nabla)$, where 
$E$ is a trivial vector bundle on $X$ and $\nabla$ is a $(V,\, \phi)$--connection on $E$. This is also a 
tensor category. An object $(F,\, \chi)$ in $\mathbf{T}(M^*)$\textbf{--Mod}, where $F$ is a finite 
dimensional vector space over $\mathbb{C}$ and $\chi\, :\, \mathbf{T}(M^*) \, \longrightarrow\, 
\mathrm{End}(F)$ is a $\mathbb{C}$--algebra homomorphism, gives rise to a $(V,\, \phi)$--connection 
$\nabla_{V, \phi, \chi}$ on the trivial vector bundle $\mathcal{O}_X \otimes_{\mathbb C} F$ (which need not 
be flat). Thus, we get a functor $\mathcal{G}_{(V, \phi)} \ :\ \mathbf{T}(M^*)\text{--}\mathbf{Mod}\ 
\longrightarrow\ \mathcal{MC}_{dR}^{tr}(V, \phi, X)$ (see \eqref{eq:f2}). We prove the following (see 
Theorem \ref{thm:5}):

\begin{theorem}
\label{thm:0.5}
The functor $\mathcal{G}_{(V, \phi)}$ is an equivalence of $\mathbb{C}$--linear tensor categories.
\end{theorem}

\section{Neutral Tannakian categories of Lie algebroid connections}
\label{TCLC}

A Lie algebroid on a compact connected Riemann surface $X$ is a holomorphic vector bundle $V\, \longrightarrow\, X$,
together with an ${\mathcal O}_X$--linear homomorphism $$\phi\, :\, V\, \longrightarrow\, TX,$$ called the anchor
map, and a structure of a $\mathbb{C}$--Lie algebra on the sheaf of locally defined holomorphic sections of $V$
$$
[-, \,-] \ :\ V\otimes_{\mathbb C} V \ \longrightarrow\ V
$$
such that $$[s,\, f\cdot t]\,=\, f\cdot [s,\, t]+\phi(s)(f)\cdot t$$ for all locally defined
holomorphic sections $s,\, t$ of $V$ and all locally defined holomorphic functions $f$ on $X$.
Note that the pair $(TX,\, {\rm Id}_{TX})$ is a Lie algebroid; the Lie algebra structure on
$TX$ is given by the Lie bracket operation of vector fields.

A Lie algebroid $(V,\, \phi)$ on $X$ is called \textit{split} if there is a holomorphic homomorphism
$\eta\, :\, TX\, \longrightarrow\, V$ such that
\begin{equation}\label{eta}
\phi\circ\eta\ =\ \text{Id}_{TX}.
\end{equation}
A Lie algebroid $(V,\, \phi)$ on $X$ is called \textit{nonsplit} if it is not split.

Take a Lie algebroid $(V,\, \phi)$ on $X$.
Let $\phi^*\,:\, K_X \, \longrightarrow\, V^*$ be the dual of $\phi$.
A \emph{Lie algebroid connection} on a holomorphic vector bundle $E$ on $X$ 
is a $\mathbb{C}$--linear map 
$$
\nabla \ :\ E\ \longrightarrow\ E\otimes V^*
$$
such that $$\nabla (fs) \,=\, f \nabla (s) + s\otimes \phi^*(df), $$ where $s$, as before, is any locally
defined holomorphic section of $E$ and $f$ is any locally defined
holomorphic function on $X$. 

A Lie algebroid connection on $E$ will also be called a $(V,\, \phi)$--connection on $E$ or simply
a $\phi$--connection on $E$.

When $(V,\, \phi)\,=\, (TX,\, {\rm Id}_{TX})$, a $(V,\, \phi)$--connection on $E$ is a holomorphic
connection on $E$ in the usual sense \cite{At2}.

It may be mentioned that by
choosing the Lie algebroid appropriately, a wide range of other algebraic and differential geometric objects
can as well be interpreted as Lie algebroid connections. For instance, Higgs bundles, \cite{Hi, Si1}, twisted Higgs
bundles, \cite{Ni1,GGPN}, logarithmic connections, \cite{De,Ni2}, meromorphic connections, \cite{Bo,BS}, and a broad
subclass of Simpson's notion of $\Lambda$-modules, \cite{Si2, To2}, can all be understood as Lie algebroid connections
for suitable choices of the Lie algebroid $(V,\, \phi)$.

For any Lie algebroid $(V,\,\phi)$, and any $n\, \geq\, 0$, there is a $\mathbb C$--linear homomorphism
$$
d^n_V\ :\ \bigwedge\nolimits^n V^* \ \longrightarrow\ \bigwedge\nolimits^{n+1} V^*
$$
which is constructed as follows:
\begin{equation}\label{d0}
d_V^0(f)\ =\ \phi^*(df)
\end{equation}
for any locally defined holomorphic function $f$
on $X$. To construct $d^n_V$ for $n\, \geq\, 1$, take locally defined holomorphic sections $\omega \,\in\,
\bigwedge^n V^*$ and $v_1,\,\cdots,\, v_{n+1} \,\in\, V$; then
\begin{equation}\label{d10}
d^n_V(\omega)(v_1,\, \cdots,\,v_{n+1})\ =\ \sum_{i=1}^{n+1} (-1)^{i+1}\phi(v_i)(\omega(v_1,\,\cdots,\,
\widehat{v}_i,\, \cdots,\, v_{n+1}))
\end{equation}
$$
+\sum_{1\le i<j\le n+1}(-1)^{i+j} \omega\left ([v_i,\, v_j],\, v_1,\,\cdots,\,
\widehat{v}_i,\, \cdots,\,\widehat{v}_j,\, \cdots,\, v_{n+1}\right).
$$
It can be easily checked that $d^{n+1}_V \circ d^{n}_V = 0$ for every $n \geq 0$, and it follows that 
$$\left (\bigwedge\nolimits^\bullet V^*,\,d_V \right) \ =\
\bigoplus_{n\geq 0} \left(\bigwedge\nolimits^n V^*,\,d^n_V\right)$$
is a differential graded complex; it
is called the Chevalley-Eilenberg-de Rham complex for $(V,\,\phi)$ (see \cite{BMRT}, \cite{LSX},
\cite{BR} for details).
Note that when $(V,\,\phi)\,=\, (TX,\,{\rm Id}_{TX})$, then $(\bigwedge\nolimits^\bullet V^*,\,d_V)$
is the holomorphic de Rham complex of $X$.

Given a Lie algebroid connection $\nabla \,:\, E\,\longrightarrow\, E\otimes V^*$, consider the
following composition of operators
$$
E\,\,\stackrel{\nabla}{\longrightarrow}\,\, E\otimes V^* \,\,\xrightarrow{\,\,\,\nabla \wedge {\rm Id}_{V^*}+
{\rm Id}_E\otimes d^1_V\,\,\,} \,\, E\otimes \bigwedge\nolimits^2 V^*.
$$
It is straightforward to check that this operator $E\, \longrightarrow\, E\otimes \bigwedge\nolimits^2 V^*$
is ${\mathcal O}_X$--linear, and hence it is given by a holomorphic section
$$
{\mathcal K}(\nabla)\,\, \in\,\, H^0(X,\, \text{End}(E)\otimes \bigwedge\nolimits^2 V^*).
$$
This section ${\mathcal K}(\nabla)$ is called the \textit{curvature} of $\nabla$. The 
Lie algebroid connection $\nabla$ is called \textit{integrable} (or \textit{flat}) if
we have ${\mathcal K}(\nabla)\,=\, 0$.

Consider the following short exact sequence of jet bundles for $E$:
\begin{equation}\label{e0}
0\, \longrightarrow\, E\otimes K_X \, \stackrel{\alpha}{\longrightarrow}\, J^1(E)
\,\stackrel{\beta}{\longrightarrow}\, J^0(E)\,=\,E \, \longrightarrow\, 0.
\end{equation}
We recall that the fiber of $J^1(E)$ over any $x\, \in\, X$ is the space of
all holomorphic sections of $E$ over the first order infinitesimal neighborhood
of $x$. The homomorphism $\beta$ in \eqref{e0} is the restriction map that sends
a section of $E$ over the first order infinitesimal neighborhood of $x$ to the
evaluation of the section at $x$. We have the homomorphism 
\begin{equation}\label{ed}
\Delta\ :\ E\otimes K_X\ \longrightarrow\ (E\otimes V^*)\oplus J^1(E)
\end{equation}
that sends any $e\otimes w\, \in\, (E\otimes K_X)_x$, where $x\, \in\, X$, $e\, \in\, E_x$ and $w\,\in\,
(K_X)_x$, to
$$
(-e\otimes\phi^*_x(w),\,\, \alpha_x(e\otimes w))\,\,\in\,\, (E\otimes V^*)_x\oplus J^1(E)_x,
$$
where $\phi^*$ is the dual of $\phi$ and $\alpha$ is the homomorphism in \eqref{e0}. Note
that $\Delta$ in \eqref{ed} is fiberwise injective because $\alpha$ is so. Now define the quotient
\begin{equation}\label{e10}
J^1_V(E) \,\, :=\,\, ((E\otimes V^*)\oplus J^1(E))/\Delta(E\otimes K_X).
\end{equation}
Consider the composition of maps
$$
(E\otimes V^*)\oplus J^1(E)\, \longrightarrow\, J^1(E) \, \stackrel{\beta}{\longrightarrow}\, E,
$$
where $\beta$ is the homomorphism in \eqref{e0} and the first map is the natural projection. This composition
of homomorphisms evidently vanishes on $\Delta(E\otimes K_X)\, \subset\, (E\otimes V^*)\oplus J^1(E)$ (see
\eqref{ed} for $\Delta$) because $\beta\circ\alpha\,=\, 0$ (see \eqref{e0}), and hence it produces a
surjective homomorphism
\begin{equation}\label{eb}
\beta'\,\,:\,\, J^1_V(E)\,\,=\,\,((E\otimes V^*)\oplus J^1(E))/\Delta(E\otimes K_X)
\, \,\longrightarrow\,\, E.
\end{equation}
Let
\begin{equation}\label{ea}
\alpha'\,\,:\,\, E\otimes V^*\,\, \longrightarrow\,\, J^1_V(E)
\end{equation}
be the composition of maps
$$
E\otimes V^*\, \hookrightarrow\, (E\otimes V^*)\oplus J^1(E)\, \longrightarrow\, ((E\otimes V^*)\oplus 
J^1(E))/\Delta(E\otimes K_X)\,=\, J^1_V(E),
$$
where $(E\otimes V^*)\oplus J^1(E)\, \longrightarrow\, J^1_V(E)$ is the quotient
map (see \eqref{e10}). Consider the composition of maps
\begin{equation}\label{ea2}
\beta'\circ\alpha'\, \, :\,\, E\otimes V^*\,\, \longrightarrow\,\, E,
\end{equation}
where $\alpha'$ and $\beta'$ are constructed in \eqref{ea} and \eqref{eb} respectively.
It is straightforward to check that $\beta'\circ\alpha'$ vanishes identically.
Note that the image of $\alpha'$ in
\eqref{ea} is precisely the kernel of $\beta'$ in \eqref{eb}. Consequently, we have
a short exact sequence
\begin{equation}\label{e-1}
0\, \longrightarrow\, E\otimes V^* \, \stackrel{\alpha'}{\longrightarrow}\, 
J^1_V(E) \, \stackrel{\beta'}{\longrightarrow}\, E \, \longrightarrow\, 0
\end{equation}
of holomorphic vector bundles on $X$.

The vector bundle $E$ admits a holomorphic $(V,\, \phi)$--connection if and only if the short exact
sequence in \eqref{e-1} splits holomorphically. See \cite{ABKS} for a criterion for the existence
of Lie algebroid connections on holomorphic vector bundles over $X$.

Let 
\begin{equation}\label{eq:c1}
\mathcal{C}_{dR}(V, \phi, X)
\end{equation}
denote the category whose objects are pairs $(E,\, \nabla)$, where
$E$ is a holomorphic vector bundle on $X$ and $\nabla$ is an {\it integrable}
holomorphic $(V,\, \phi)$--connection on $E$. A morphism from an
object $(E,\, \nabla)$ to another object $(E',\, \nabla')$ is an ${\mathcal O}_X$--linear
homomorphism $\Phi \,: \,E \, \longrightarrow\,E'$ such that 
\begin{equation}\label{eP}
\nabla'\,\circ \,\Phi \ =\ (\Phi \otimes {\rm Id}_{V^*}) \,\circ \,\nabla.
\end{equation}

Let $(E,\, \nabla)$ be a holomorphic $(V, \,\phi)$--connection. Then, the dual of $\nabla$ is a
holomorphic $(V,\, \phi)$--connection 
$$\nabla^* \,:\, E^*\ \longrightarrow\ E^* \otimes V^*$$
on $E^*$ uniquely determined by the identity
$$(\nabla^* (v)) (s) \ = \ \phi^*(d (v(s))) \, - \, (v \otimes {\rm Id}_{V^*})( \nabla (s)), $$
where $v$ (respectively, $s$) is any locally defined holomorphic section of $E^*$
(respectively, $E$).

Let $(E,\, \nabla)$ and $(E',\, \nabla')$ be two $(V,\, \phi)$--connections over $X$. Then $\nabla
\otimes {\rm Id}_{E'}+ {\rm Id}_E\otimes\nabla'$ is a $(V,\, \phi)$--connection on $E\otimes E'$.
Also $\nabla\oplus \nabla'$ is a $(V,\, \phi)$--connection on $E\oplus E'$.

If the anchor map $\phi \,:\, V\, \longrightarrow\, TX$ is not surjective, then there exists a point $x \,\in\,
X$ such that $\phi_x \,=\, 0$, because $TX$ is a line bundle. In other words, $\phi$ factors through the
subsheaf $TX\otimes{\mathcal O}_X(-x)\,\subset\, TX$. Therefore, on a neighborhood of $x \,\in\, X$, the
cokernel of a morphism between $(V, \, \phi)$--connections need not be torsionfree. 
For example, take $V\,=\, TX\otimes {\mathcal O}_X(-x_0)$, where $x_0\, \in\, X$ is a point, and set $\phi$ to be 
the natural inclusion map $TX\otimes {\mathcal O}_X(-x_0)\, \hookrightarrow\, TX$. Then the de Rham differential
induces a Lie algebroid connection on both ${\mathcal O}_X$ and ${\mathcal O}_X(-x_0)$. The natural inclusion
map ${\mathcal O}_X(-x_0)\, \hookrightarrow\, {\mathcal O}_X$ is Lie algebroid connection preserving, while
the quotient for this inclusion map is a torsion sheaf supported at $x_0$.

For rigid abelian tensor categories see \cite[p. 118, Definition 1.14]{DMOS}. 
We have the following theorem.

\begin{theorem}\label{Thm:1}
Suppose that the anchor map $\phi \,: \, V\, \longrightarrow\, TX$ is surjective. Then
$\mathcal{C}_{dR}(V, \phi, X)$ in \eqref{eq:c1} is a rigid abelian tensor category. 
\end{theorem} 

\begin{proof}
Denote by ${\mathcal K}\, \subset\, V$ the kernel of $\phi$, so we have a short exact sequence
of holomorphic vector bundles
\begin{equation}\label{e1p}
0\, \longrightarrow\, {\mathcal K}\, \longrightarrow\, V \, \stackrel{\phi}{\longrightarrow}\,
TX \, \longrightarrow\, 0.
\end{equation}
Let $U\, \subsetneq\, X$ be a Zariski open subset, so the complement $X\setminus U\, \subset\, X$ is a nonempty
finite subset. Let
\begin{equation}\label{e2p}
0\, \longrightarrow\, {\mathcal K}\big\vert_U\, \longrightarrow\, V\big\vert_U \,
\xrightarrow{\,\,\,\phi_U\,\,\,}\, TU \, \longrightarrow\, 0,
\end{equation}
where $\phi_U\,=\, \phi\big\vert_U$, be the restriction, to $U$, of the exact sequence in \eqref{e1p}. Since
$U$ is an affine variety, it follows that $H^1(U,\, \text{Hom}(TU,\, {\mathcal K})\big\vert_U)\,=\, 0$. Hence
the exact sequence in \eqref{e2p} splits holomorphically. Let
$$
\varphi\ :\ TU \ \longrightarrow\ V\big\vert_U
$$
be a holomorphic homomorphism such that $\phi_U\circ\varphi\,=\, {\rm Id}_{TU}$.

Let $E$ be be coherent analytic sheaf on $X$ equipped with a $(V,\,\phi)$--connection $\nabla$. Then
$$
({\rm Id}_E\otimes \varphi^*)\circ\nabla\ :\ E \ \longrightarrow\ (E\otimes K_X)\big\vert_U
$$
is a holomorphic connection $E\big\vert_U$. Since $E\big\vert_U$ admits a holomorphic connection, it
follows that $E\big\vert_U$ is locally free.

Now moving the affine open subset of $X$ we conclude that $E$ is locally free on entire $X$.

Let $(E,\, \nabla)$ and $(E',\, \nabla')$ be $(V,\,\phi)$--connections, and let
$$\widehat{\Phi} \ : \ (E,\, \nabla) \, \longrightarrow\, (E',\, \nabla')$$ be a homomorphism.
So $\widehat{\Phi}$ is given by an ${\mathcal O}_X$--linear homomorphism $\Phi\, :\, E\,
\longrightarrow\, E'$ satisfying \eqref{eP}. Consider the quotient sheaf $E'/\Phi(E)$. From \eqref{eP}
it follows that $\Phi(E)\, \subset\, E'$ is preserved by the $(V,\,\phi)$--connection $\nabla'$, and
hence $E'/\Phi(E)$ is equipped with a $(V,\,\phi)$--connection induced by $\nabla'$. Consequently,
the coherent analytic sheaf $E'/\Phi(E)$ is locally free, if it is nonzero. Hence
$\Phi(E)$ is a holomorphic subbundle of $E'$. From this it follows that
$\mathcal{C}_{dR}(V, \phi, X)$ is a rigid abelian tensor category.
\end{proof}

Let 
\begin{equation}
\label{eq:v1}
\mathcal{V}ect_{\mathbb{C}}
\end{equation}
denote the category of finite dimensional vector spaces over
$\mathbb{C}$. Fix a point $x_0 \,\in\, X$. Define a functor 
\begin{equation}\label{funct}
\omega_{x_0} \ :\ \mathcal{C}_{dR}(V, \phi, X) \ \longrightarrow \ \mathcal{V}ect_{\mathbb{C}}
\end{equation}
that sends any $(V,\, \phi)$--connection $(E,\, \nabla)$ to the fiber $E_{x_0}$ of $E$ over $x_0$.
For neutral Tannakian categories, see \cite[p. 138, Definition 2.19]{DMOS}, \cite{Sa}, \cite{No}. 

\begin{proposition}\label{Prop1}
Suppose that the anchor map $\phi \ : \ V\ \longrightarrow\ TX$ is surjective. Then
$\mathcal{C}_{dR}(V, \phi, X)$ is a neutral Tannakian category with fiber functor
$\omega_{x_0}$ (constructed in \eqref{funct}).
\end{proposition}

\begin{proof}
Let ${\mathcal E}\, :=\, (E,\, \nabla)$ and ${\mathcal E}'\, :=\, (E',\, \nabla')$ be $(V,\,\phi)$--connections.
Take any homomorphism
$$\widehat{\Phi}\ :\ {\mathcal E}\ \longrightarrow\ {\mathcal E}',$$
so $\widehat{\Phi}$ is given by ${\mathcal O}_X$--linear homomorphism
$\Phi \,: \,E \, \longrightarrow\,E'$ that satisfies \eqref{eP}.
We have a homomorphism
\begin{equation}\label{ga}
\gamma\ :\ \text{Hom}({\mathcal E},\, {\mathcal E}')\ \longrightarrow\ \text{Hom}(E_{x_0},\,E'_{x_0})
\end{equation}
that sends any $\widehat{\Phi}\, \in\, \text{Hom}({\mathcal E},\, {\mathcal E}')$ to
$\Phi(x_0)\, \in\, \text{Hom}(E_{x_0},\,E'_{x_0})$.

We need to show that $\gamma$ in \eqref{ga} is injective. To prove this, take any $\widehat{\Phi}\, \in\,
\text{Hom}({\mathcal E},\, {\mathcal E}')$ such that $\gamma (\widehat{\Phi})\,=\, 0$. This implies
that
$$
\dim (E'/(\Phi(E)))\otimes ({\mathcal O}_X/ {\mathcal O}_X(-x_0)) \ \geq\ \dim E'_{x_0}\ =\ \text{rank}(E').
$$
On the other hand, $E'/(\Phi(E))$ is locally free, as shown in the proof of Theorem \ref{Thm:1}.
In other words, $E'/(\Phi(E))$ is locally free with ${\rm rank}(E'/(\Phi(E)))\, \geq\, \text{rank}(E')$.
This implies that $\Phi\,=\, 0$. Consequently, the homomorphism $\gamma$ in \eqref{ga} is injective.
\end{proof}

A neutral Tannakian category produces a pro-algebraic affine group scheme over $\mathbb{C}$
\cite[p. 138, Definition 2.19]{DMOS}, \cite{Sa}, \cite[p. 77, Theorem 1.1]{No}. When $\phi$ is
surjective, let 
\begin{equation}
\label{eq:gs1}
\Upsilon_{(V,\phi)}(X, x_0)
\end{equation}
be the pro-algebraic affine group scheme corresponding to the neutral Tannakian category
$(\mathcal{C}_{dR}(V, \phi, X),\, \omega_{x_0})$ in Proposition \ref{Prop1}.

\section{The Tannakian subcategory $\mathcal{T}_{dR}(V, \phi, X)$}

\begin{lemma}\label{lem1}
Take a holomorphically trivial vector bundle $W$ on $X$. Let $S\, \subset\, W$ be coherent analytic
subsheaf of degree zero. Then $S$ is a holomorphically trivial vector bundle.
\end{lemma}

\begin{proof}
If $S\,=\, W$, then the lemma is obvious. Assume that $S\, \subsetneq\, W$.

We will show that $S$ is a subbundle of $W$. For that, consider the quotient map
$$
q\ :\ W\ \longrightarrow \ W/S.
$$
Denote by ${\mathcal T}$ the torsion part of the quotient $W/S$. If ${\mathcal T}\, \not=\, 0$, then
\begin{equation}\label{e1}
\text{degree}(q^{-1}({\mathcal T}))\,=\, \text{degree}(S)+ \text{degree}({\mathcal T})\,=\,
\text{degree}({\mathcal T}) \, >\, 0.
\end{equation}
On the other hand the vector bundle $W$ is semistable, because it is trivial. Hence
$$
\text{degree}(q^{-1}({\mathcal T})) \, \leq\, \text{degree}(W)\,=\, 0.
$$
Since this contradicts \eqref{e1}, we conclude that ${\mathcal T}\, =\, 0$. As
$W/S$ is torsionfree, it is locally free. Hence $S$ is a subbundle of $W$.

Fix a holomorphic isomorphism ${\mathcal O}_X^{\oplus n}\, \stackrel{\sim}{\longrightarrow}\, W$,
where $n\,=\, \text{rank}(W)$. Let $r\,=\, \text{rank}(S)$. The subbundle $S\, \subset\, W$ defines
a holomorphic map to the Grassmannian parametrizing the $r$ dimensional subspaces of ${\mathbb C}^n$
$$
\Phi\ :\ X \ \longrightarrow\ \text{Gr}(n, r)
$$
that sends any $x\,\in\, X$ to the subspace $S_x\, \subset\, W_x\,=\, {\mathbb C}^n$. Then
\begin{equation}\label{e2}
\Phi^* T\text{Gr}(n, r)\ =\ {\rm Hom}(S,\, W/S)\ =\ S^*\otimes (W/S).
\end{equation}
Since $\text{degree}(S)\,=\, 0\,=\, \text{degree}(W)$, we also have $\text{degree}(W/S)\,=\, 0$,
and hence it follows that $\text{degree}(S^*\otimes (W/S))\,=\, 0$. So from \eqref{e2} we know that
\begin{equation}\label{e3}
\text{degree}(\Phi^* \det T\text{Gr}(n, r))\ =\ \text{degree}(\Phi^* \bigwedge\nolimits^{r(n-r)}
T\text{Gr}(n, r))\ = \ 0.
\end{equation}
Since $\det T\text{Gr}(n, r)$ is an ample line bundle on $\text{Gr}(n, r)$, from \eqref{e3} it
follows that $\Phi$ is a constant map. This implies that $S$ is a trivial subbundle of $W$.
\end{proof}

\begin{lemma}\label{lem2}
Let $\gamma\, :\, {\mathcal O}_X^{\oplus m}\, \longrightarrow\, {\mathcal O}_X^{\oplus n}$ be
an ${\mathcal O}_X$--linear homomorphism. Then ${\rm kernel}(\gamma)$,\, ${\rm image}(\gamma)$\, and
${\mathcal O}_X^{\oplus n}/{\rm image}(\gamma)$ are all trivial holomorphic vector bundles.
\end{lemma}

\begin{proof}
The map $\gamma$ produces a holomorphic map $\widetilde{\gamma}$ from $X$ to the space
${\rm M}_{n\times m}({\mathbb C})$ of $n\times m$ matrices with complex entries. But there are no
non-constant holomorphic map from $X$ to the affine space ${\rm M}_{n\times m}({\mathbb C})$. So
$\widetilde{\gamma}$ is a constant map. The lemma follows immediately from this.
\end{proof}

Let 
\begin{equation}
\label{eq:c2}
\mathcal{T}_{dR}(V, \phi, X)
\end{equation}
be the full subcategory of $\mathcal{C}_{dR}(V, \phi, X)$ whose objects are those
integrable $(V,\, \phi)$--connections
$(E,\, \nabla)$ for which the holomorphic vector bundle $E$ is holomorphically trivial. Note that from
Lemma \ref{lem2} it follows that $\mathcal{T}_{dR}(V, \phi, X)$ is an abelian subcategory.

It is straightforward to check that the full subcategory $\mathcal{T}_{dR}(V, \phi, X)$ 
is stable under the operations of tensor product and direct sum. It is also stable under the
operation of taking dual. The $(V,\, \phi)$--connection
$$d^0_V\ :=\ \phi^* \circ d \ :\ \mathcal{O}_X \ \longrightarrow\ V^*$$
on ${\mathcal O}_X$ (see \eqref{d0})
is the identity object for tensor product; it lies in $\mathcal{T}_{dR}(V, \phi, X)$.

Let $\omega'_{x_0}$ be the restriction of $\omega_{x_0}$ (see \eqref{funct}) to $\mathcal{T}_{dR}(V, \phi, X)$.

\begin{proposition}
\label{prop:2}
The pair $(\mathcal{T}_{dR}(V, \phi, X),\, \omega'_{x_0})$ is a neutral Tannakian category.
\end{proposition}

\begin{proof}
This follows from Lemma \ref{lem1} and Lemma \ref{lem2}.
\end{proof}

Let 
\begin{equation}
\label{eq:gs2}
\Theta_{(V,\phi)}(X, x_0)
\end{equation}
be the affine group scheme over $\mathbb{C}$ corresponding to the neutral Tannakian category
$(\mathcal{T}_{dR}(V, \phi, X),\, \omega'_{x_0})$. We have the natural homomorphism 
\begin{equation}
\label{eq:quot}
q_X \ :\ \Upsilon_{(V,\phi)}(X, x_0) \ \longrightarrow \ \Theta_{(V,\phi)}(X, x_0)
\end{equation} 
of group schemes (see \eqref{eq:gs1}).

Let $f\,:\, Y \, \longrightarrow \, X$ be an \'etale holomorphic map between compact Riemann surfaces. We have its
differential $df\,:\, TY \, \longrightarrow \, f^*TX$. Given a Lie
algebroid $(V, \,\phi)$ over $X$, consider the following commutative diagram
\begin{equation}\label{eq:cd1}
\begin{gathered}
\xymatrix{
W \ar[d]^{\widehat{\phi}} \ar[r]^{p} & f^*V \ar[d]^{f^*\phi} \\
TY \ar[r]^{df} & f^*TX
}
\end{gathered}
\end{equation} 
where $W \, = \, TY \times_{f^*TX} f^*V$ is the fiber product, while $\widehat{\phi}\, :\, W \, \longrightarrow
\, TY$ and $p\,:\, W
\, \longrightarrow \, f^*V$ are the natural projections from the fiber product. Note that $W$ is the subbundle
of $TY\oplus f^*V$ whose fiber over any $y\,\in\, Y$ is the subspace of $T_yY\oplus (f^*V)_y$ consisting of all
$(a,\, b)$, where $a\,\in\, T_yY$ and $b\, \in\, (f^*V)_y$, such that $f^*\phi (b)\,=\, df (a)$.
The $\mathbb C$--Lie algebra structure on $V$ pulls back to a $\mathbb C$--Lie algebra on $f^*V$;
the $\mathbb C$--Lie algebra structures on $TY$ and $f^*V$ together produce a $\mathbb C$--Lie
algebra structure on $W$. Thus $(W,\, \widehat{\phi})$ is a Lie algebroid over $Y$. Note that the map
$p$ in \eqref{eq:cd1} is Lie algebra structure preserving.

Now, given a $(V,\, \phi)$-connection $\nabla$ on $E\,\longrightarrow\,X$, the pullback $f^*E\,
\longrightarrow\, Y$ is equipped with a $(W,\, \widehat{\phi})$--connection; this $(W,\,
\widehat{\phi} )$--connection is given by the following composition of maps
$$
f^*E \, \xrightarrow{\,\,\,\, f^*\nabla \,\,\,}\, f^*(E \otimes V^*) \, = \, (f^*E)\otimes (f^*V^*)\,
\xrightarrow{\,\,\, {\rm Id}_{f^*E}\otimes p^*\,\,\,}\, (f^*E)\otimes W^*,
$$
where $p^*$ is dual of the map $p$ in \eqref{eq:cd1}. The above $(W,\, \widehat{\phi})$--connection on $f^*E$ will
be denoted by $f^*\nabla$.

Thus, we obtain tensor functors
$$f^{\sharp} \ :\ \mathcal{C}_{dR}(V, \phi, X) \ \longrightarrow \ \mathcal{C}_{dR}(W, \widehat{\phi}, Y), $$
$$f^{\sharp} \ : \ \mathcal{T}_{dR}(V, \phi, X) \ \longrightarrow \ \mathcal{T}_{dR}(W, \widehat{\phi}, Y)$$
defined by $(E,\, \nabla)\,\longmapsto\, (f^*E,\, f^* \nabla)$, where $\mathcal{C}_{dR}(W, \widehat{\phi}, Y)$ and
$\mathcal{T}_{dR}(W, \widehat{\phi}, Y)$ are constructed just as $\mathcal{C}_{dR}(V, \phi, X)$ and
$\mathcal{T}_{dR}(V, \phi, X)$ are done. Moreover, let $y_0 \,\in\, Y$ and $x_0 \,\in\, X$
be such that $f(y_0) \,= \,x_0$. Then, we have homomorphisms of group schemes
$$f_* \ :\ \Upsilon_{(W,\widehat{\phi})}(Y, y_0)\ \longrightarrow\ \Upsilon_{(V,\phi)}(X, x_0), $$
and $$f_* \ :\ \Theta_{(W,\widehat{\phi})}(Y, y_0)\ \longrightarrow\ \Theta_{(V,\phi)}(X, x_0), $$
where $ \Upsilon_{(V,\phi)}(X, x_0)$ and $\Theta_{(V,\phi)}(X, x_0)$ are defined in \eqref{eq:gs1}
and \eqref{eq:gs2} respectively, while $\Upsilon_{(W,\widehat{\phi})}(Y, y_0)$ and
$\Theta_{(W,\widehat{\phi})}(Y, y_0)$ are constructed analogously.

We will study the characters of the affine group schemes $\Upsilon_{(V,\phi)}(X, x_0)$ and
$\Theta_{(V,\phi)}(X, x_0)$. Let $\mathbb{G}_m$ and $\mathbb{G}_a$ respectively be the multiplicative and
additive group of scalars. For an affine group scheme $G$ over $\mathbb{C}$, let 
\begin{equation}
\label{eq:ch1}
\mathbb{X}(G) \ = \ \text{Hom} (G,\,\, \mathbb{G}_m)
\end{equation}
be the group of characters of $G$, and let
\begin{equation}
\label{eq:ch2}
\mathbb{X}_a(G) \ =\ \text{Hom}(G,\,\, \mathbb{G}_a)
\end{equation}
be the group of additive characters of $G$. Note that $\mathbb{X}_a(G)$ is naturally equipped with the
structure of a $\mathbb{C}$-vector space. Using the standard immersion 
$$
\mathbb{G}_a \ \longrightarrow\ \text{GL}(2, \mathbb{C}),\ \ \,
\alpha\, \longmapsto\, \begin{bmatrix}
1 & \alpha\\
0 & 1
\end{bmatrix}
$$
one can realize the vector space $\mathbb{X}_a(G)$ as the vector space
$\text{Ext}_G(\mathbf{1}, \, \mathbf{1})$ parametrizing the extensions of the trivial representation
of dimension one of $G$ by itself.

Denote by $\text{Pic}(X)$ the Picard group of $X$, and $\text{Pic}^0(X)\, \subset\, \text{Pic}(X)$ is
the subgroup consisting of degree zero holomorphic line bundles. Let
\begin{equation}\label{d12}
\text{Pic}(X)_0\, \subset\, \text{Pic}(X)
\end{equation}
be the locus of holomorphic line bundles that admit an integrable Lie algebroid connection.
Note that $\text{Pic}(X)_0$ is a subgroup. If $\text{rank}(V)\,=\, 1$, and the anchor map
$\phi$ is surjective, then clearly we have
$$
\text{Pic}(X)_0\ =\ \text{Pic}(X),
$$
becuase in that case the anchor map is an isomorphism. Let
\begin{equation}\label{d11}
\mathrm{H}^0(X,\, V^*)^0\ :=\ \text{kernel}(d^1_V)\ \subset\ \mathrm{H}^0(X,\, V^*),
\end{equation}
where $d^1_V$ is the homomorphism in \eqref{d10}.

\begin{theorem}\label{thm:2}
Suppose the anchor map $\phi$ is surjective.
\begin{enumerate}
\item[(a)] The homomorphism
\begin{equation}\label{eq:t1}
\Psi\ :\ \mathrm{H}^0(X,\, V^*)^0 \ \longrightarrow \ \mathbb{X} (\Theta_{(V,\phi)}(X, x_0))
\end{equation}
(see \eqref{d11}) that sends any $\alpha\,\in\, \mathrm{H}^0(X,\, V^*)^0$ to the isomorphism class
$(\mathcal{O}_X,\, d^0_V + \alpha)$ (see \eqref{d0}) is an isomorphism.

\item[(b)] The following two hold:
\begin{enumerate}
\item[(1)] The group $\mathbb{X}(\Upsilon_{(V,\phi)}(X, x_0))$
fits into the short exact sequence
$$
1 \,\longrightarrow \, \mathbb{X} (\Theta_{(V,\phi)}(X, x_0)) \, \longrightarrow \,
\mathbb{X}(\Upsilon_{(V,\phi)}(X, x_0)) \, \longrightarrow \, \mathrm{Pic}(X)_0 \,\longrightarrow\, 1
$$
(see \eqref{d12}.

\item[(2)] If the Lie algebroid $(V,\,\phi)$ is split (see \eqref{eta}), then the group $\mathbb{X}(\Upsilon_{(V,
\phi)}(X, x_0))$ fits into the short exact sequence
\begin{equation}\label{s1}
1 \,\longrightarrow \, \mathbb{X} (\Theta_{(V,\phi)}(X, x_0)) \, \longrightarrow \,
\mathbb{X}(\Upsilon_{(V,\phi)}(X, x_0)) \, \longrightarrow \, \mathrm{Pic}^0(X)\, \longrightarrow\, 1.
\end{equation}
\end{enumerate}
\end{enumerate}
\end{theorem}

\begin{proof}
Given any $(V, \,\phi)$--connection 
$\nabla$ on $\mathcal{O}_X$, we have $\nabla-d^0_V\, \in \,\mathrm{H}^0(X,\, V^*)^0$. Thus,
$\nabla \,=\, d^0_V + \alpha$, where $\alpha \,\in \,\mathrm{H}^0(X,\, V^*)^0$. Consequently, $\Psi$
in \eqref{eq:t1} is an isomorphism.

Statement (1) follows by sending any rank one integrable Lie algebroid connection $(L,\,\nabla)$
to $L$.

To prove (2), assume that the Lie algebroid $(V,\,\phi)$ is split. Then a holomorphic line bundle $\xi$ on $X$
admits a Lie algebroid connection if and only if $\text{degree}(\xi))\,=\, 0$ \cite[p.~345, Theorem 1.1]{ABKS}.
If $\xi$ is a holomorphic line bundle on $X$ degree zero, then $\xi$ admits an usual holomorphic connection,
and an usual holomorphic connection on $\xi$ produces an integrable Lie algebroid connection on $\xi$ for
$(V,\, \phi)$. These imply that $\text{Pic}(X)_0\ =\ \text{Pic}^0(X)$.

So we have a homomorphism $\mathbb{X}(\Upsilon_{(V,\phi)}(X, x_0)) \, \longrightarrow \, \mathrm{Pic}^0(X)$
that sends any pair $(\xi,\, \nabla)$, where $\xi$ is a holomorphic line bundle on $X$ of degree zero and
$\nabla$ is a Lie algebroid connection on $\xi$, to $\xi$. This homomorphism is surjective, and its
kernel is evidently $\mathbb{X} (\Theta_{(V,\phi)}(X, x_0))$. Therefore, we get the short exact sequence in
\eqref{s1}.
\end{proof}

\section{The category $\mathcal{T}_{dR}(V, \phi, X)$ and Hopf algebra}

Let $(V, \,\phi)$ be a holomorphic Lie algebroid over the compact Riemann surface $X$ such that
$\phi$ is surjective and $\mathrm{rank}(V) \,\geq\, 2$. Consider the finite dimensional complex vector spaces
\begin{equation}\label{j1}
L \,:=\, \mathrm{H}^0(X,\, K_X),\ \ \, M \, :=\, \mathrm{H}^0(X,\, V^*),\ \ \, N\, :=\, \mathrm{H}^0(X,
\,\bigwedge\nolimits^2 V^*).
\end{equation}
The dual $\phi^* \,:\, K_X \longrightarrow \,V^*$ of the anchor map induces a linear map
$$
\phi^*_X \otimes \phi^*_X \ : \ L \otimes L\ \longrightarrow\ M \otimes M$$
on the tensor product. There is a canonical alternating $\mathbb{C}$-linear map 
\begin{equation}
\label{eq:h1}
\alpha \,:\, M \otimes M\, \longrightarrow \,N 
\end{equation}
with transpose
\begin{equation}
\label{eq:h2}
\alpha^* \,:\, N^*\, \longrightarrow \, M^* \otimes M^*.
\end{equation}
Now, consider the composition of maps
\begin{equation}
\label{eq:c11}
\beta\ :=\ \alpha\circ (\phi^*_X \otimes \phi^*_X)\ :\ L \otimes L \ \longrightarrow\ N
\end{equation}
which is again an alternating $\mathbb{C}$-linear map with transpose
\begin{equation}\label{eq:c21}
\beta^* \, : \, N^*\ \longrightarrow L^*\ \otimes L^*.
\end{equation}

Let $\mathbf{T}(L^*)$ be the tensor algebra on the vector space $L^*$, and let $\mathcal{I}_{V,\phi, \beta}$
be the ideal in $\mathbf{T}(L^*)$ generated by $\mathrm{Im}(\beta^*)$, where $\beta^*$ is the homomorphism in
\eqref{eq:c21}. Note that $\mathcal{I}_{V, \phi, \beta}$ is a homogeneous ideal of $\mathbf{T}(L^*)$. Define 
\begin{equation}\label{eq:h3}
\mathfrak{B}_{V, \phi, \beta}\,\ :=\,\ \mathbf{T}(L^*) / \mathcal{I}_{V, \phi, \beta}.
\end{equation}
This $\mathfrak{B}_{V, \phi, \beta}$ has a natural grading induced from the grading of $\mathbf{T}(L^*)$.
For an explicit expression for the above maps, fix a basis $\{u_i\}_{i =1}^l$ of $L$, a basis
$\{v_i\}_{i = 1}^m$ of $M$ and a basis $\{w_i\}_{i=1}^n$ of $N$. Write $\{u_i^*\}_{i =1}^l$, 
$\{v_i^*\}_{i =1}^m$ and $\{w_i^*\}_{i = 1}^n$ for the respective dual bases. It is straightforward to
check that if $$\beta (u_i \otimes u_j) \,=\, \sum_{k = 1}^m \, \gamma^{ij}_k \, w_k, $$
where $\gamma^{ij}_k \,\in\, \mathbb{C}$, then
\begin{equation}
\label{eq:h4}
\beta^* (w_k^*) \,=\, \sum_{1 \leq i, j \leq m} \, \gamma^{ij}_k \,\, u^*_i \otimes u^*_j.
\end{equation}

Note that the tensor algebra $\mathbf{T}(L^*) $ can be canonically identified with the free algebra
$\mathbb{C}\{x_1,\, \cdots,\, x_l\}$. Let $\mathfrak{A}$ be the ideal of $\mathbb{C}\{x_1,\, \cdots,\, x_l\}$
generated by the elements 
\begin{equation}
\label{eq:h5}
\sum_{1 \leq i, j \leq l} \, \gamma^{ij}_k\,\, x_i x_j, \,\,\,\,\,\,\, k \,=\, 1,\, \cdots,\, n. 
\end{equation}
Then, in view of \eqref{eq:h4}, the algebra $\mathfrak{B}_{V,\phi, \beta}$ (see \eqref{eq:h3}) can be
canonically identified with the quotient $\mathbb{C}\{x_1,\, \cdots,\, x_l\} / \mathfrak{A}$.
Since $\beta$ in \eqref{eq:h1} is alternating, the expression in \eqref{eq:h5} becomes 
\begin{equation}
\label{eq:h6}
\sum_{1\leq i, j\leq l} \, \gamma^{ij}_k\,\, x_i x_j\ = \
\sum_{1\leq i < j\leq l} \gamma^{ij}_k \, [x_i,\, x_j].
\end{equation}
Consider the category $\mathcal{V}ect_{\mathbb{C}}$ defined in \eqref{eq:v1}. Given $E \,\in\,
\mathcal{V}ect_{\mathbb{C}}$, and $\Psi_1,\, \cdots,\, \Psi_l \,\in\, \mathrm{End}(E)$, the association
$x_i\, \longmapsto \,\Psi_i$ defines a representation of 
$\mathfrak{B}_{V,\phi, \beta}$ if and only if we have
\begin{equation}
\label{eq:rep}
\sum_{1\leq i < j\leq l} \gamma^{ij}_k \, [\Psi_i,\, \Psi_j]\ =\ 0,\, \,\,\, \forall \,\,\, 1
\,\leq\, k \,\leq\, n.
\end{equation}

Let $\mathcal{L}(L^*)$ be the free Lie algebra on the vector space $L^*$ so that $\mathbf{T}(L^*)$ is the
universal enveloping algebra of $\mathcal{L}(L^*)$ \cite[II.3.1, p.~32, Theorem 1]{Bour}. In view of \eqref{eq:h6},
if each $u_i^*$ is abbreviated by $x_i$, we have
$$\sum_{1\leq i< j\leq l} \gamma^{ij}_k \, [x_i,\, x_j] \ \in \ \mathcal{L}(L^*), \,\,\,\,\,\,
\forall\,\,\, \,k \,=\, 1, \,\cdots,\, l.$$

Let $\mathfrak{K}_{V, \phi, \beta}$ be the Lie ideal of $\mathcal{L}(L^*)$ generated by the collection
$\{\, \sum_{1\leq i< j\leq l} \gamma^{ij}_k \, [x_i,\, x_j] \,\}_{k = 1}^l$. Then, the algebra
$\mathfrak{B}_{V, \phi, \beta}$ in \eqref{eq:h3} is the universal enveloping algebra of the quotient Lie
algebra $\mathcal{L}(L^*) / \mathfrak{K}_{V, \phi, \beta}$ \cite[Proposition 1]{BHS}. Recall that for a Lie
algebra $\mathfrak{g}$, the universal enveloping algebra $\mathbf{U}(\mathfrak{g})$ has a natural structure
of a Hopf algebra \cite[p.~58, 3.2.2]{Sw}. Similarly, $\mathbf{T}(L^*)$ is also a Hopf algebra, and
the quotient map
$$\mathbf{T}(L^*)\, \longrightarrow \, \mathfrak{B}_{V, \phi, \beta}$$
is actually a morphism of Hopf algebras.

For an associative algebra $\mathcal{A}$ over $\mathbb{C}$, let $\mathcal{A}$\textbf{--Mod} denote the category 
of left $\mathcal{A}$--modules that are of finite dimension over $\mathbb{C}$.

Let 
\begin{equation}
\label{eq:l1}
\mathfrak{L}_{V, \phi, \beta}
\end{equation}
denote the Lie algebra $\mathcal{L}(L^*) / \mathfrak{K}_{V, \phi, \beta}$. Then, we have the
canonical equivalence 
\begin{equation}
\label{eq:eq1}
{\mathfrak{L}_{V, \phi, \beta}}\textbf{--Mod}\ \xrightarrow{\,\,\,\sim\,\,\,}\
{\mathfrak{B}_{V, \phi, \beta}}\textbf{--Mod}
\end{equation}
of $\mathbb{C}$-linear categories.

We can equip the category $\mathfrak{B}_{V, \phi, \beta}$\textbf{--Mod} with a tensor product structure.
Let $$\chi\ :\ \mathfrak{B}_{V, \phi, \beta}\ \longrightarrow\
\mathfrak{B}_{V, \phi, \beta} \otimes \mathfrak{B}_{V, \phi, \beta}$$ be the comultiplication.
For any two $\mathfrak{B}_{V, \phi, \beta}$--modules $E$ and $F$, the tensor product $E \otimes F$ is a
$\mathfrak{B}_{V, \phi, \beta}$--module by means of the composition $\sharp$ below:
\begin{equation*}
\xymatrix{ \mathfrak{B}_{V, \phi, \beta} \otimes E \otimes F \, \ar[r]^{\chi \otimes \mathrm{id} \otimes \mathrm{id} } \ar[drr]_{\sharp} \, & \,\,\,\,\mathfrak{B}_{V, \phi, \beta} \otimes \mathfrak{B}_{V, \phi, \beta} \otimes E \otimes F\ar@{=}[r] & (\mathfrak{B}_{V, \phi, \beta} \otimes E) \otimes (\mathfrak{B}_{V, \phi, \beta} \otimes F)\ar[d] \\
& & E \otimes F.}
 \end{equation*}

It turns out that the canonical equivalence in \eqref{eq:eq1} is a tensor equivalence.

Let 
\begin{equation}
\label{eq:c4}
\mathcal{MC}_{dR}^{tr}(V, \phi, X)
\end{equation}
denote the category whose objects are pairs $(E,\, \nabla)$, where $E$ is a trivial vector bundle on $X$ 
and $\nabla$ is a $(V,\, \phi)$--connection on $E$. Note that the $(V,\, \phi)$--connection in the category 
$\mathcal{MC}_{dR}^{tr}(V, \phi, X)$ need not be flat (same as integrable), while all $(V, 
\phi)$--connections in $\mathcal{T}_{dR}(V, \phi, X)$ are flat. Therefore, the category 
$\mathcal{T}_{dR}(V, \phi, X)$ is a full subcategory of $\mathcal{MC}_{dR}^{tr}(V, \phi, X)$.

Consider the category $\mathbf{T}(L^*)$\textbf{--Mod}. Let $W$ be an object in $\mathbf{T}(L^*)$\textbf{--Mod}.
Let
\begin{align*}
\Psi\ \in\ \mathrm{Hom}_{\mathbb{C}-\mathrm{alg}}(\mathbf{T}(L^*),\, \mathrm{End}(W))\ & \cong\
\mathrm{Hom} (L^*,\, \mathrm{End}(W)) \\
& \cong\ \mathrm{End}(W) \otimes L \\
& \cong\ \mathrm{End}(W) \otimes \mathrm{H}^0(X,\, K_X).
\end{align*}
Thus $\Psi$ gives rise to an $\mathrm{End}(W)$--valued 1--form on $X$ which is equivalent to giving a connection 
$$d_\Psi \ :\ \mathcal{O}_X \otimes W\ \longrightarrow\ (\mathcal{O}_X \otimes W) \otimes K_X $$
on $\mathcal{O}_X \otimes_{\mathbb C} W$. This connection $d_\Psi$ can be expressed
in terms of a basis $\{u_i\}_{=1}^l$ of $H^0(X,\, K_X)$ as follows:
$$d_\Psi (1 \otimes v) \ =\ \sum_{i = 1}^l (1 \otimes \Psi(u_i^*)(v)) \otimes u_i$$ for all $v \,\in\, W$.
Let $D_{V, \phi, \Psi}$ denote the following composition of homomorphisms
$$ \mathcal{O}_X \otimes W\ \xrightarrow{\,\,\,d_{\Psi}\,\,\,} (\mathcal{O}_X \otimes W) \otimes K_X
\ \xrightarrow{\,\,\,(\mathrm{id}_{\mathcal{O}_X \otimes_{\mathbb C} W}) \otimes \phi^*\,\,\,}\ 
(\mathcal{O}_X \otimes_{\mathbb C} W) \otimes V^* \ =\ W\otimes_{\mathbb C}V^* .$$
Note that $D_{V, \phi, \Psi}$ is a $(V, \,\phi)$--connection on the trivial vector bundle
$\mathcal{O}_X \otimes W$.
Thus, the pair $(W,\,\Psi)$ gives rise to a $(V,\, \phi)$--connection $D_{V, \phi, \Psi}$ on the trivial
vector bundle $\mathcal{O}_X \otimes_{\mathbb C} W$. This connection $D_{V, \phi, \Psi}$
can be explicitly expressed in terms of basis $\{u_i\}_{=1}^l$ of $H^0(X,\, K_X)$ as follows:
$$D_{V, \phi, \Psi} (1 \otimes v) \ =\ \sum_{i = 1}^l (1 \otimes \Psi(u_i^*)(v)) \otimes\phi^* (u_i) \,$$
for all $v \,\in\, W$. Denote the pair $(\mathcal{O}_X \otimes_{\mathbb C} W,\, D_{V, \phi, \Psi})$ by 
\begin{equation}
\label{eq:pair1}
\mathcal{F}_{(V, \phi)}(W,\, \Psi).
\end{equation}

Let $\mathcal{K}(D_{V, \phi, \Psi})$ denote the curvature of the $(V,\, \phi)$--connection $D_{V, \phi, \Psi}$.
Since $D_{V, \phi, \Psi}$ is obtained from the usual connection $d_\Psi$, and we have
$\bigwedge^2 K_X \,=\, 0$, it is easy to see that $\mathcal{K}(D_{V, \phi, \Psi}) \,=\, 0$.

Thus, we have a functor 
\begin{equation}
\label{eq:f1}
\mathcal{F}_{(V, \phi)} \ :\ \mathbf{T}(L^*)\text{--}\mathbf{Mod}\ \longrightarrow\ \mathcal{T}_{dR}(V, \phi, X)
\end{equation}
that sends a $\mathbf{T}(L^*)$--module $(W,\, \Psi)$ to the flat $(V,\, \phi )$--connection 
$(\mathcal{O}_X \otimes W,\, D_{V, \phi, \Psi})$.

Next, consider the tensor algebra $\mathbf{T}(M^*)$ and the category $\mathbf{T}(M^*)$\textbf{--Mod},
where $M$ is defined in \eqref{j1}. Let $F$ be an object in $\mathbf{T}(M^*)\textbf{--Mod}$.
As observed above, any $\mathbb{C}$--algebra homomorphism $\chi\, :\, \mathbf{T}(M^*) \, \longrightarrow\,
\mathrm{End}(F)$ gives rise to a $(V,\, \phi)$--connection
$\nabla_{V, \phi, \chi}$ on the trivial vector bundle $\mathcal{O}_X \otimes_{\mathbb C} F$
(which need not be flat). Thus, we get a functor 
\begin{equation}
\label{eq:f2}
\mathcal{G}_{(V, \phi)} \ :\ \mathbf{T}(M^*)\text{--}\mathbf{Mod}\ \longrightarrow\
\mathcal{MC}_{dR}^{tr}(V, \phi, X)
\end{equation}
that sends a $\mathbf{T}(M^*)$--module $(F,\, \chi)$ to the $(V,\, \phi )$--connection
$(\mathcal{O}_X \otimes_{\mathbb C} F,\, \nabla_{V, \phi, \chi})$.

Now, we describe the tensor product structure on $\mathbf{T}(M^*)\text{--}\mathbf{Mod}$. Let $\Phi \,:\,
\mathbf{T}(M^*) \, \longrightarrow\, \mathrm{End}(E)$ and $\Phi' \,:\, \mathbf{T}(M^*) \, \longrightarrow\,
\mathrm{End}(E')$ be representations of two objects in $\mathbf{T}(M^*)\text{--}\mathbf{Mod}$. We define a
new representation
$\Phi \boxtimes \Phi' \, : \, \mathbf{T}(M^*) \, \longrightarrow \,\mathrm{End}(E \otimes E')$ as follows:
$$
\Phi \boxtimes \Phi' (\tau) \, = \, \Phi (\tau) \otimes\mathrm{Id}_{E'} \,+ \, \mathrm{Id}_{E} \otimes \Phi' (\tau)
$$
for all $\tau\, \in\, M^*$; next, extended $\Phi \boxtimes \Phi'$ to entire $\mathbf{T}(M^*)$
multiplicatively. Note that this is the tensor structure on the category 
$\mathbf{T}(M^*)$\textbf{--Mod} defined by the Hopf algebra structure of $\mathbf{T}(M^*)$ \cite[p. 
58]{Sw}. The above two representations $\Phi$ and $\Phi'$ give two $(V,\, \phi)$-connections 
$(\mathcal{O}_X \otimes_{\mathbb C} E,\, \nabla_{V, \phi, \Phi})$ and $(\mathcal{O}_X \otimes_{\mathbb C} 
E',\, \nabla_{V, \phi, \Phi'})$ respectively. It is not hard to see that the representation $\Phi \boxtimes 
\Phi' \, : \, \mathbf{T}(M^*) \, \longrightarrow \,\mathrm{End}(E \otimes E')$ gives a $(V,\, 
\phi)$--connection on $\mathcal{O}_X \otimes_{\mathbb C} (E \otimes E')$ which is given by the tensor 
product of $(V, \,\phi)$-connections $\nabla_{V, \phi, \Phi}$ and $\nabla_{V, \phi, \Phi'}$. Thus, the 
functor $\mathcal{G}_{(V, \phi)} $ in \eqref{eq:f2} is between two tensor categories. We have the 
following theorem.

\begin{theorem}
\label{thm:5}
The functor $\mathcal{G}_{(V, \phi)}$ in \eqref{eq:f2} is an equivalence of $\mathbb{C}$--linear tensor
categories.
\end{theorem}

\begin{proof}
Let $(\mathcal{O}_X \otimes E, \,\nabla)$ be an object in $\mathcal{MC}_{dR}^{tr}(V, \phi, X)$. Then, we have a $\mathbb{C}$--linear map 
$$
\nabla \, :\ \mathcal{O}_X \otimes E \ \longrightarrow\ (\mathcal{O}_X \otimes E) \otimes V^*
$$
which gives an $\mathrm{End}(E)$--valued global section of $V^*$ over $X$. In view of the following isomorphism
$$ \mathrm{Hom}_{\mathbb{C}} (M^*,\, \mathrm{End}(E)) \ \cong \ \mathrm{End}(E) \otimes_{\mathbb{C}} \mathrm{H}^0(X,\, V^*),
$$
there exists a unique $\mathbb{C}$--linear map $\chi_{_\nabla} \, :\,M^* \, \longrightarrow \,
\mathrm{End}(E)$ such that 
\begin{equation}
\label{eq:e-5.1}
\nabla (1 \otimes s ) \ = \ \sum_{i = 1}^m (1 \otimes \chi_{_\nabla}(v_i^*)(s)) \otimes v_i,
\end{equation}
where $s \,\in\, E$ and $\{v_i\}_{i = 1}^m$ is a basis of $M$ while $\{v_i^*\}_{i = 1}^m$ is the
corresponding dual basis of $M^*$.

Consider the pair $(E,\, \chi_{_\nabla})$ which is an object in $\mathbf{T}(M^*)\text{--}\mathbf{Mod}$. Then, by definition, $\mathcal{G}_{(V, \phi)} ((E, \chi_{_\nabla}))$ is equal to the $(V,\, \phi )$--connection
$(\mathcal{O}_X \otimes_{\mathbb C} E,\, \nabla_{V, \phi, \chi_{_\nabla}})$. Recall that, by definition, $\nabla_{V, \phi, \chi_{_\nabla}}$ can be expressed in terms of basis as follows:
\begin{equation}
\label{eq:e-5.2}
\nabla_{V, \phi, \chi_{_\nabla}} (1 \otimes s )\ = \ \sum_{i = 1}^m (1 \otimes \chi_{_\nabla}(v_i^*)(s)) \otimes v_i,
\end{equation}
where $s \,\in\, E$ and $\{v_i\}_{i = 1}^m$ is a basis of $M$
while $\{v_i^*\}_{i = 1}^m$ is the corresponding dual basis of $M^*$.
In view of \eqref{eq:e-5.1} and \eqref{eq:e-5.2}, we have $\nabla_{V, \phi, \chi_{_\nabla}} = \nabla$. 
Thus, the functor $\mathcal{G}_{(V, \phi)} \ :\ \mathbf{T}(M^*)\text{--}\mathbf{Mod}\ \longrightarrow\
\mathcal{MC}_{dR}^{tr}(V, \phi, X)$ in \eqref{eq:f2} is essentially surjective, and it is easy to show that it is fully faithful. This completes the proof.
\end{proof}

\section*{Acknowledgements}
I.B. is partially supported by a J. C. Bose Fellowship (JBR/2023/000003).
 A.S. is partially supported by SERB SRG Grant SRG/2023/001006. A.S. would like to thank Shiv Nadar University for their hospitality during his visit to I.B., where the work was initiated.

\end{document}